\documentclass{amsart}
\pdfoutput=1
\usepackage[T1]{fontenc}
\usepackage[utf8]{inputenc}
\usepackage{amstext}
\usepackage{amsthm}
\usepackage{amssymb}

\theoremstyle{remark}
\newtheorem*{rem*}{Remark}
\theoremstyle{plain}
\newtheorem{thm}{Theorem}
\theoremstyle{definition}
\newtheorem{defn}[thm]{Definition}
\theoremstyle{plain}
\newtheorem{prop}[thm]{Proposition}
\newtheorem{cor}[thm]{Corollary}
\theoremstyle{remark}
\newtheorem{rem}[thm]{Remark}
\theoremstyle{plain}
\newtheorem{lem}[thm]{Lemma}

\begin{document}
\title[Projectivization of Model Spaces]{Gram Matrices, Conjugations, Model Spaces, Projectivizations}
\author{Richard Rochberg}

\begin{abstract}
A finite dimensional model space $H$ can be rescaled to a space with
a regular conjugation operator, a conjugate linear isometric involution
which interchanges the kernel functions and their dual basis. Equivalently,
the Gram matrix of the rescaled space is a complex orthogonal matrix.

Here we study the implications of having those structures. We will
show that either of them characterizes model spaces and, using them,
we give additional characterizations: one involving the shape of the
unit ball of the multiplier algebra, and another based on the configuration
of the associated point set in the complex ball.

We also investigate $\mathbb{P}(H)$, the projectivization of $H$.
We build a map of the disk into a rational normal curve $\Gamma$
in $\mathbb{P}(H)$ which contains the projective images of the kernel
functions and their dual basis. The conjugation on $H$ induces an
involution on $\Gamma$ interchanging those two sets. Conversely,
if the projectivization of $H$ has those features, then $H$ is a
rescaling of a model space. 
\end{abstract}

\maketitle

\section{Introduction}

We begin with an informal discussion of the contents. Precise definitions
and statements of results are in later sections.

A finite dimensional model space $H$ is a reproducing kernel Hilbert
space (RKHS) whose kernel functions are kernel functions of the classical
Hardy space. We denote its projectivization by $\mathbb{P}(H)$. Here
we study descriptions of those spaces and characterizations of them
modulo natural equivalences.

Every model space $H$ has a rescaling which has a regular conjugation
operator, an antilinear isometric involution mapping the kernel basis
to its dual basis. Equivalently, the Gram matrix $G$ of $H$ is orthogonal:
$\overline{G}=G^{t}=G^{-1}$. (Note: for us, ``orthogonal'' does
not imply real valued.)

Having an orthogonal Gram matrix, or equivalently a regular conjugation,
is a rigidity which substantially constrains the structure of $H$
and related constructs. We study the roles of these constraints in
describing and characterizing model spaces.

Two ideas recur in our analysis. First, there is a substantial geometric
component to the descriptions: the Gram matrix is orthogonal, the
associated set in the complex ball must lie in a complex geodesic,
the projectivized kernel functions must sit in a rational normal curve,
and there are constraints on the geometry of the unit ball of the
multiplier algebra.

Second is the ubiquity of the conjugation operator on $H$ and the
closely associated involutions on $\mathbb{P}(H)$. Having an orthogonal
Gram matrix is equivalent to having a regular conjugation; the conjugation
implements the passage from multiplier operators to their adjoints,
and it gives an isometric involution mapping $H$ to its dual space.
It descends to (and is a lifting of) an involution on $\mathbb{P}(H)$
which acts involutively on the rational normal curve containing the
descriptive data from $H$.

The next section has definitions, background, and preliminary results.
The section after that has statements of our results: results about
Hilbert spaces, about complex balls, about multiplier algebras, and
about projective spaces. Section~\ref{sec:The-Proofs} contains the
proofs of those results. A final section has brief discussions of
some extensions of these ideas.

\begin{rem*}
This manuscript is a corrected, revised, and expanded version of the
preprint \emph{Characterizing Model Spaces Among the Finite Dimensional
RKHS with Pick Kernels}, arXiv:2110.07680. 
\end{rem*}

\begin{rem*}
While developing this work the author benefited from many helpful
conversations with the artificial intelligence services ChatGPT, Gemini,
and DeepSeek. They contributed both thematic information and technical
suggestions. 
\end{rem*}

\section{Background}
\label{sec:Background}

General references for the material in this section include \cite{ACG,AM,ARSW2,GMR,Go,GP,GR,Ha,Ru}.

\subsection{RKHS}
\label{subsec:RKHS}

A finite dimensional reproducing kernel Hilbert space is a finite
dimensional Hilbert space $H$ together with a designated basis $\{k_{i}\}^{n}_{i=1}\subset H$
of vectors called reproducing kernels. Let $G=G(H)$ be the Gram matrix
of $H$, the $n\times n$ matrix 
\begin{equation}
G=G(H)=(g_{ij})^{n}_{i,j=1}=\bigl(\langle k_{i},k_{j}\rangle\bigr)^{n}_{i,j=1}.\label{gram matrix}
\end{equation}

There is a natural metric $\delta=\delta_{H}$ defined on the set
of kernels of $H$ or, equivalently, on their index set given by 
\begin{equation}
\delta_{H}(k_{i},k_{j})=\delta(k_{i},k_{j})=\delta_{H}(i,j)=\sqrt{1-\frac{|g_{ij}|^{2}}{g_{ii}g_{jj}}}.\label{dist}
\end{equation}
(As here, we sometimes use the indices as a shorthand for the kernels.)
More information about $\delta$ is in \cite{ARSW1} and \cite{R1}.

We denote the dual basis of $H$ by $\{k^{\#}_{i}\}^{n}_{i=1}$; that
is, $k^{\#}_{i}\in H$ and $\langle k_{i},k^{\#}_{j}\rangle=\delta_{ij}$
for $1\leq i,j\leq n$. Notice that the Hilbert space $H$ with vectors
$\{k^{\#}_{i}\}^{n}_{i=1}$ as its set of reproducing kernels is also
an RKHS; we denote it by $H^{\#}$. When that inner product is expressed
using the bases $\{k_{i}\}$ and $\{k^{\#}_{i}\}$ it takes a familiar
form: 
\begin{equation}
\left\langle \sum^{n}_{i=1}a_{i}k_{i},\sum^{n}_{i=1}b_{i}k^{\#}_{i}\right\rangle _{H}=\sum^{n}_{i=1}a_{i}\overline{b_{i}}.\label{pairing}
\end{equation}

Two RKHS, $H$ and $\tilde{H}$, with reproducing kernels $\{k_{i}\}^{n}_{i=1}$
and $\{\tilde{k}_{i}\}^{n}_{i=1}$ respectively are said to be rescalings
of each other if there are nonzero scalars $\{\lambda_{i}\}^{n}_{i=1}$
so that for $1\leq i,j\leq n$, $\langle k_{i},k_{j}\rangle=\lambda_{i}\overline{\lambda_{j}}\langle\tilde{k}_{i},\tilde{k}_{j}\rangle$.
This is an equivalence relation which we denote $H\sim\tilde{H}$.
(To simplify discussion we do not allow rescalings which permute the
indices.) The conditions we consider interact well with rescalings;
for instance, if $H\sim\tilde{H}$ then $\delta_{H}(k_{i},k_{j})=\delta_{\tilde{H}}(\tilde{k}_{i},\tilde{k}_{j})$
and $H^{\#}\sim\tilde{H}^{\#}$.

If $H\sim\tilde{H}$ then the Gram matrices of the two spaces, $G$
and $\tilde{G}$, are related by conjugation by an invertible diagonal
matrix $D$, namely $G=D\tilde{G}D^{*}$, and we say the two matrices
are diagonal rescalings of each other.

Given an RKHS $H$ there is another space we can construct from it,
the conjugated space $\bar{H}$. Suppose $H$ is an RKHS with inner
product $\langle\cdot,\cdot\rangle$. Let $\bar{H}$ be the conjugate
space, the RKHS formed by the same vector space with the same kernel
functions but with a new inner product $[\cdot,\cdot]$ given by conjugating
that of $H$: 
\begin{equation}
[f,g]=\overline{\langle f,g\rangle}=\langle g,f\rangle.\label{conjugate space}
\end{equation}
If the Gram matrix of $H$ is $G$, then the Gram matrix of $\bar{H}$
is $\bar{G}$. In particular, given that the Gram matrix of $H^{\#}$
is $G^{-1}$, we see that $\bar{H}\sim H^{\#}$ if and only if $\bar{G}$
is a diagonal rescaling of $G^{-1}$, or, equivalently, $G$ is a diagonal
rescaling of an orthogonal matrix.

\subsection{The complex ball}
\label{subsec:The-complex-unit}

Let $\mathbb{B}_{n}$ be the unit ball of complex $n$-space $\mathbb{C}^{n}$;
general references are \cite{Go,Ru}.

The ball carries a transitive group of conformal automorphisms, $\operatorname{Aut}(\mathbb{B}_{n})$.
The Bergman metric is an $\operatorname{Aut}(\mathbb{B}_{n})$-invariant
metric on the ball characterized by that invariance together with
the fact that at the origin it agrees to second order with the Euclidean
metric. Another commonly used invariant metric on the ball is the
pseudohyperbolic metric $\delta$, which is characterized by invariance
together with the fact that the $\delta$-distance between the origin
$o$ of the ball and any other point $z$ is $|z|$. Taking note of
the invariance and the normalization at the origin, we see that if
$z,w\in\mathbb{B}_{n}$, $\phi\in\operatorname{Aut}(\mathbb{B}_{n})$,
and $\phi(z)=o$, then 
\begin{equation}
\delta(z,w)=\delta(\phi(z),\phi(w))=\delta(o,\phi(w))=|\phi(w)|.\label{distance}
\end{equation}
The length metric induced by $\delta$ is the Bergman metric.

Segments of Euclidean straight lines through the origin in the ball
are real geodesic segments (real dimension one) in the Bergman metric,
and every real geodesic segment is the $\operatorname{Aut}(\mathbb{B}_{n})$-image
of such a model. The complex analogs of these geodesics, the so-called
complex geodesics (real dimension two, complex dimension one), are
totally geodesic complex submanifolds. The unit disk $\mathbb{B}_{1}$
sitting in $\mathbb{B}_{n}$ is an example, and every other complex
geodesic is an image of this $\mathbb{B}_{1}$ under an element of
$\operatorname{Aut}(\mathbb{B}_{n})$. Any two distinct points in the
ball are contained in a unique real geodesic and a unique complex
geodesic.

\subsection{DA spaces}
\label{subsec:DA-spaces}

For $n$ a positive integer and $\zeta\in\mathbb{B}_{n}$, define
the Drury--Arveson kernel $k_{\zeta}$ by 
\begin{equation}
k_{\zeta}(z)=\frac{1}{1-\langle z,\zeta\rangle},\qquad z\in\mathbb{B}_{n}.\label{DA jerbek}
\end{equation}
Here $\langle z,\zeta\rangle$ is the Hermitian inner product on $\mathbb{C}^{n}$.
We define the inner product of two kernels by $\langle k_{\alpha},k_{\beta}\rangle=k_{\alpha}(\beta)$.
With this inner product the Drury--Arveson space, $DA_{n}$, is the
Hilbert space generated by the kernel functions $\{k_{z}:z\in\mathbb{B}_{n}\}$.
In particular, noting the formulas for the kernel functions, $DA_{1}$
is the classical Hardy space $H^{2}$.

For $X$ a finite subset of some $\mathbb{B}_{m}$, define the RKHS
$DA_{m}(X)$ to be the subspace of $DA_{m}$ spanned by $\{k_{x}:x\in X\}$
and having those functions as kernel functions. Denote by $\mathcal{P}$
the collection of RKHS which are rescalings of spaces $DA_{m}(X)$.
By a classical result of Agler--McCarthy \cite{AM}, those spaces
are exactly the finite dimensional RKHS with irreducible complete
Pick kernels. Note for later that if $H\in\mathcal{P}$, then no entry
of its Gram matrix is zero. This follows from (\ref{DA jerbek}) and
the definition of rescaling.

The Hilbert space structure of $DA_{m}(X)$ is closely related to
the conformal geometry of $X$ regarded as a subset of $\mathbb{B}_{m}$
\cite{ARSW1,R1,R2}. In particular if $m=1$ then $\delta=\delta_{DA_{1}(X)}$
is the classical pseudohyperbolic metric on the unit disk. For $x_{i},x_{j}\in X\subset\mathbb{B}_{1}$
and $\delta=\delta_{DA_{1}(X)}$ we have 
\begin{equation}
\delta(k_{x_{i}},k_{x_{j}})=\delta(x_{i},x_{j})=\left|\frac{x_{i}-x_{j}}{1-\overline{x_{i}}x_{j}}\right|.\label{disk psh}
\end{equation}
More generally, if $H$ is any $DA_{n}(X)$, then \cite[4.1]{R1}
\begin{equation}
\text{$\delta_{H}$ is the restriction to $X$ of the pseudohyperbolic metric of $\mathbb{B}_{n}$.}\label{delta is}
\end{equation}
Furthermore the rescaling equivalence class of an $H=DA_{m}(X)$ is
determined by the conformal equivalence class of $X$ and does not
depend on the dimension $m$.

\begin{thm}
\label{conformal equivalence} \cite[Thm.~3.2]{R2} Suppose $X,Y$
are finite sets in some $\mathbb{B}_{n}$. Then $DA_{n}(X)\sim DA_{n}(Y)$
if and only if there is $\Phi\in\operatorname{Aut}(\mathbb{B}_{n})$
with $\Phi(X)=Y$. If $m>n$ and $X'$ is the image of $X$ under
the natural inclusion of $\mathbb{B}_{n}$ into $\mathbb{B}_{m}$,
then $DA_{n}(X)\sim DA_{m}(X')$. 
\end{thm}

\subsection{Subspaces and superspaces}
\label{subsec:Subspaces-and-superspaces}

A regular subspace of an RKHS is a subspace which respects the RKHS
structure. Specifically, if $H$ is a finite dimensional RKHS with
kernel functions $\{k_{\alpha}\}_{\alpha\in X}$ and if for some $Y\subset X$
the subspace $J$ spanned by $\{k_{\beta}\}_{\beta\in Y}$ is regarded
as an RKHS with those functions as its kernel functions, then we say
$J$ is a regular subspace of $H$. Clearly if $H\in\mathcal{P}$
then $J\in\mathcal{P}$.

Expressions built from Gram matrix entries can be passed between a
space $H$ and a regular subspace $J$. For instance, given $H,J,X,Y$
as above and $y,y'\in Y$, using (\ref{dist}) we have $\delta_{H}(k_{y},k_{y'})=\delta_{J}(k_{y},k_{y'})$.
Also, if $J$ is a regular subspace of a $DA_{k}(X)$, and hence is
$DA_{k}(Y)$ for some $Y\subset X$, then knowing that three points
of $Y$ are in a complex geodesic implies that those points, regarded
as points in $X$, are also in a complex geodesic.

\subsection{Model spaces}
\label{subsec:Model-spaces}

Basic facts about model spaces are in \cite{GMR,GP,GR}.

A model space is a finite dimensional RKHS whose kernel functions
are the Hardy space kernels associated with a finite set $X=\{x_{1},\dots,x_{n}\}\subset\mathbb{B}_{1}$.
In particular, $H$ can be identified with the space $DA_{1}(X)$.

There is another description of these spaces which makes the function
theory of $H$ more accessible. Suppose $B$ is a Blaschke product
with simple zeros at the points of $X$. Thus $B=\prod^{n}_{i=1}B_{i}$,
where for $x_{i}\in X$, $x_{i}\neq0$, 
\begin{equation}
B_{i}(z)=\frac{|x_{i}|}{x_{i}}\frac{x_{i}-z}{1-\overline{x_{i}}z}\label{factor}
\end{equation}
and $B_{i}(z)=z$ if $x_{i}=0$. Multiplication by $B$ generates the
invariant subspace $BH^{2}$ of $H^{2}$, and $K_{B}$ is defined
to be the orthogonal complement of $BH^{2}$: 
\[
H^{2}=K_{B}\oplus BH^{2}.
\]
(We will not consider the general model spaces in which $B$ is an
arbitrary inner function.) We view $K_{B}$ as an RKHS by declaring
the functionals of evaluation at the points of $X$ to be reproducing
kernels. Because $K_{B}$ is a subspace of $H^{2}$, those functionals
can be identified with the functions $\{k_{i}(z)=1/(1-\overline{x}_{i}z):i=1,\dots,n\}$.
To see this, recall from Hardy space theory that for each $i$ and
each $f\in H^{2}$ we have $\langle f,k_{i}\rangle=f(x_{i})$. This
reproducing property together with the fact that these functions lie
in $K_{B}=(BH^{2})^{\perp}$ shows that $\{k_{i}\}$ are the functions
traditionally called reproducing kernels in this context.

\begin{defn}
\label{In-summary--the} The following spaces are the same or are
tautological rescalings of each other and we call any of them a model
space: the space $K_{B}=(BH^{2})^{\perp}$ just described, the space
$DA_{1}(X)$, and the RKHS whose kernel functions are the Hardy space
reproducing kernels for the points of $X$. More generally we denote
by $\mathcal{M}$ the collection of those spaces along with all spaces
rescaling equivalent to one of them.
\end{defn}

\subsection{Conjugations on model spaces}
\label{subsec:Conjugations-on-model}

A conjugation operator on a Hilbert space $H$ is an antilinear isometric
involution $C$ of $H$; that is, $\|Ch\|=\|h\|$ for all $h\in H$
and $C^{2}=I$. It follows by polarization that for $f,g\in H$, $\langle f,g\rangle=\langle Cg,Cf\rangle$.
We call a conjugation operator on an RKHS a \emph{regular conjugation}
if it maps the kernel vectors to the dual basis vectors. For more about
conjugations see \cite{GP,GP2,GPP}.

Each $K_{B}$ carries a conjugation operator $C=C_{B}$ given by 
\begin{equation}
C_{B}f=B\overline{zf},\label{j}
\end{equation}
\cite{GMR,GP,GR}. In equation~(\ref{j}) the functions in $H^{2}$
are identified with their boundary values on the unit circle, and
(\ref{j}) is an equation involving those boundary value functions.
Starting from (\ref{j}) it is not hard to evaluate $C=C_{B}$ on
the kernel functions \cite{GP,GMR}. This yields 
\begin{equation}
Ck_{j}(z)=\begin{cases}
\dfrac{B(z)}{z-x_{j}} & \text{if }z\neq x_{j},\\[2ex]
B'(x_{j}) & \text{if }z=x_{j}.
\end{cases}\label{conjugation formjla}
\end{equation}
Hence, for $1\leq i,j\leq n$, 
\begin{equation}
\langle k_{i},Ck_{j}\rangle=\overline{B'(x_{i})}\delta_{ij}.\label{almost conjugation}
\end{equation}
Thus $C$ is not a regular conjugation. In the next section we will
see how to modify the situation to obtain a regular conjugation.

\subsection{Regular conjugations, dual bases, and Gram matrices}
\label{subsec:Regular-conjugations--dual}

This section has some algebraic results and basic functional analysis
about conjugations, regular conjugations, dual spaces, and Gram matrices.
Some of these results will be used later; others are included to help
form context for these topics. Certainly much of this is well known.
The proofs are straightforward and we will be sketchy.

Several parts of the next proposition are direct computational consequences
of the definitions. Those hold for general finite dimensional RKHS
and do not require the spaces to be in $\mathcal{P}$. In other parts
we explicitly suppose $H\in\mathcal{P}$.

Let $H$ be a finite dimensional RKHS with kernel functions $\{k_{i}\}$
and dual basis, the kernel functions of $H^{\#}$, denoted by $\{k^{\#}_{i}\}$.
Denote their Gram matrices by $G=(g_{ij})$ and $\Gamma=(\gamma_{ij})$,
respectively.

\begin{prop}
\label{general properties} Let $H$ be a finite dimensional RKHS
with notation as above. 
\begin{enumerate}
\item The Gram matrix of the dual basis $\{k^{\#}_{i}\}$ is the inverse
of the Gram matrix of the basis $\{k_{i}\}$: $\Gamma=G^{-1}$. 
\item The dual basis is obtained from the basis by applying the matrix $\Gamma$:
$k^{\#}_{s}=\sum^{n}_{r=1}\gamma_{sr}k_{r}$. 
\item Suppose $C$ is a conjugation operator on $H$ and that for nonzero
$\{c_{i}\}$ we have 
\[
\langle k_{i},Ck_{j}\rangle=c_{i}\delta_{ij},\qquad1\leq i,j\leq n.
\]
Let $\tilde{H}$ be the rescaling of the RKHS $H$ which is the same
Hilbert space but has the new reproducing kernels $\{\tilde{k}_{i}\}$
defined by $\tilde{k}_{i}=c^{-1/2}_{i}k_{i}$, $1\leq i\leq n$. Then
$C$, still acting on the Hilbert space $H$, is a regular conjugation
operator on $\tilde{H}$; that is, 
\[
\langle\tilde{k}_{i},C\tilde{k}_{j}\rangle=\delta_{ij},\qquad1\leq i,j\leq n.
\]
\item Every model space has a rescaling after which it has a regular conjugation. 
\item If $H$ has an antilinear operator $C$ which maps the kernels to
the dual kernels and is an involution, then $H$ has an orthogonal
Gram matrix: $G^{-1}=G^{t}=\overline{G}$. 
\item If $H$ has an antilinear operator $C$ which maps the kernels to
the dual kernels and is isometric, then $H$ has an orthogonal Gram
matrix. 
\item Conversely, if the Gram matrix of $H$ is orthogonal, then $H$ has
a regular conjugation. 
\item If $H$ has a regular conjugation $C$, then the bilinear map $B$
defined by 
\[
B(f,g)=\langle f,Cg\rangle
\]
is a nondegenerate complex bilinear duality mapping on $H$. 
\item Suppose $H=DA_{k}(X)$ for some $k,X$. Let $\overline{X}$ be the
set obtained from $X$ by replacing the coordinates of each point
by their complex conjugates. If the Gram matrix of $H$ is $G$, then
the Gram matrix of $DA_{k}(\overline{X})$ is $\overline{G}$. In
particular, $DA_{k}(X)$ has a regular conjugation operator if and
only if $DA_{k}(X)^{\#}\sim DA_{k}(\overline{X})$. In particular
the space $DA_{k}(\overline{X})$ and the space $\overline{DA_{k}(X)}$
built using the description in Section~\ref{subsec:RKHS} have different
descriptions but the same Gram matrices.
\item If there is an antilinear automorphism $R$ of $H$ which conjugates
all the multiplier operators to their adjoints, that is, for all $m\in M(H)$,
\begin{equation}
RmR=m^{*},\label{multiplier thing}
\end{equation}
then $H$ has a rescaling after which $R$ is a regular conjugation.
The alternative hypothesis 
\begin{equation}
RmR^{-1}=m^{*}\label{multiplier thing-1}
\end{equation}
implies the same conclusion. 
\end{enumerate}
\end{prop}

\begin{proof}
The first two statements are verified by straightforward computation.

In the third statement it is clear that $\tilde{H}$ is a rescaling.
The underlying Hilbert space is unchanged; hence we still know $C$
is isometric and involutive. To check that it is a regular conjugation
we compute, for $1\leq i,j\leq n$, 
\begin{align}
\langle\tilde{k}_{i},C\tilde{k}_{j}\rangle & =\langle c^{-1/2}_{i}k_{i},Cc^{-1/2}_{j}k_{j}\rangle=\langle c^{-1/2}_{i}k_{i},\overline{c_{j}}^{-1/2}Ck_{j}\rangle\label{conjugation rescaling}\\
 & =c^{-1/2}_{i}c^{-1/2}_{j}\langle k_{i},Ck_{j}\rangle=c^{-1/2}_{i}c^{-1/2}_{j}c_{i}\delta_{ij}=\delta_{ij}.\nonumber 
\end{align}

For the fourth statement, use the third statement together with the
computational fact (\ref{almost conjugation}), which tells us what
values of $c_{i}$ to use.

For (5) we compute, for $1\leq i\leq n$,
\begin{align*}
k_{i} & =C^{2}k_{i}=Ck^{\#}_{i}=C\sum^{n}_{s=1}\gamma_{is}k_{s}\\
 & =\sum^{n}_{s=1}\overline{\gamma_{is}}k^{\#}_{s}=\sum^{n}_{s=1}\sum^{n}_{t=1}\overline{\gamma_{is}}\gamma_{st}k_{t}.
\end{align*}
Having this for all $i$ implies $\overline{\Gamma}\Gamma=I$. Thus
$\Gamma$ is orthogonal and hence so is its inverse $G$.

For (6) we compute, for any scalars $\{a_{i}\}$, 
\begin{align*}
\sum^{n}_{i,j=1}a_{i}\overline{a_{j}}g_{ij} & =\left\Vert \sum^{n}_{i=1}a_{i}k_{i}\right\Vert ^{2}=\left\Vert C\sum^{n}_{i=1}a_{i}k_{i}\right\Vert ^{2}\\
 & =\left\Vert \sum^{n}_{i=1}\overline{a_{i}}k^{\#}_{i}\right\Vert ^{2}=\sum^{n}_{i,j=1}\overline{a_{i}}a_{j}\gamma_{ij}.
\end{align*}
The last expression is real and hence can be replaced by its complex
conjugate without changing the value. Then comparing the first and
last terms and noting that the $\{a_{i}\}$ were arbitrary, we conclude
that $G=\overline{\Gamma}$. Because $G=\Gamma^{-1}$, this shows
$\Gamma$ is orthogonal and hence so is its inverse $G$.

To prove (7), we start by taking note of the equation in (2) and define
a map $C$ of kernel functions into $H$ by $Ck_{s}=\sum^{n}_{r=1}\gamma_{sr}k_{r}$.
Because $G$ is orthogonal, $Ck_{i}=k^{\#}_{i}$ for all $i$. Extend
C to all of $H$ as a conjugate linear map. Using the fact that
$G$ is orthogonal and $C$ is conjugate linear, the computations
in items (5) and (6) are reversible: the first shows $C$ is involutive
($C^{2}=I$), and the second shows $C$ is isometric. Together these
facts show $C$ is a regular conjugation.

Item (8) follows directly from the definitions, as does the description
in (9) of the Gram matrix of $DA_{k}(\overline{X})$. The second statement
in (9) follows because having an orthogonal Gram matrix is equivalent
to having a regular conjugation.

For the tenth statement first note that it is an easy computation
with kernel functions that if $H$ is a model space then its regular
conjugation $C$ can play the role of $R$ in (\ref{multiplier thing}).
That classical fact is fundamental in the theory of truncated Toeplitz
operators \cite{GP,Sa}.

Suppose now that we have an $R$ as described in (\ref{multiplier thing}).
Setting $m=1$ in equation~(\ref{multiplier thing}) we see that
$R$ is an involution, $R^{2}=I$. Now select an index $i$ and let
$m_{i}$ be the multiplier with values $m_{i}(x_{j})=\delta_{ij}$.
Using equation~(\ref{multiplier thing}) with the choice $m=m_{i}$
and applying both sides to $k_{i}$ gives 
\[
Rm_{i}Rk_{i}=m^{*}_{i}k_{i}.
\]
A straightforward check shows $m^{*}_{i}k_{i}=k_{i}$, which evaluates
the right-hand side. On the left-hand side, note that the range of
$m_{i}$ is the span of $k^{\#}_{i}$, and hence for some scalar $\gamma\neq0$
we have $Rk^{\#}_{i}=\gamma k_{i}$. Applying $R$ to both sides we
find $Rk_{i}=\overline{\gamma}^{-1}k^{\#}_{i}$. Hence, as shown in
the proof of (3), after rescaling $H$ the operator $R$ is an antilinear
involution which interchanges the kernel basis and its dual basis.
The computation in the proof of item (5) shows that the Gram matrix
of the rescaled space is orthogonal, and item (7) then implies $R$
is an isometry. Together these facts show $R$ is a regular conjugation.

The proof using the alternative hypothesis (\ref{multiplier thing-1})
is similar. 
\end{proof}

\subsection{Multipliers}
\label{subsec:Multipliers}

Suppose $H\in\mathcal{P}$, $H=DA_{m}(Y)$ with kernel functions $\{k_{\alpha}\}_{\alpha\in Y}$.
Let $M(H)$ be the multiplier algebra of $H$ and $M(H)_{1}$ its
unit ball. For $W\subset Y$ and $\alpha\notin W$ set 
\begin{equation}
m(W,\alpha)=\sup\bigl\{\Re(m(\alpha)):m\in M(H)_{1},\,m(w)=0\text{ for all }w\in W\bigr\}.\label{defube nyktuokuer}
\end{equation}
Let $M(W,\alpha)$ be the multiplier of norm one for which that supremum
is attained. Also, let $F(W,\alpha)$ be the function $h\in H$ with
$\|h\|\leq1$ which vanishes on $W$ and maximizes $\Re(h(\alpha))$.

\begin{prop}
\label{prop:multiplier properties} For $H,W,M,\alpha$ as above: 
\begin{enumerate}
\item 
\begin{equation}
M(W,\alpha)\frac{k_{\alpha}}{\|k_{\alpha}\|}=F(W,\alpha).\label{mk_eq_f}
\end{equation}
\item For any distinct $\alpha,\beta\in Y$, $m(\{\alpha\},\beta)=\delta(\alpha,\beta)$. 
\item If $\alpha,\beta,\gamma\in Y$ are distinct, then 
\begin{equation}
m(\{\alpha,\beta\},\gamma)\geq m(\{\alpha\},\gamma)m(\{\beta\},\gamma)=\delta(\alpha,\gamma)\delta(\beta,\gamma),\label{3 pt multiplier}
\end{equation}
with equality holding if and only if $\alpha,\beta,\gamma$ lie in
a single complex geodesic. 
\end{enumerate}
\end{prop}

\begin{proof}
The first statement is a fact about $H\in\mathcal{P}$ \cite[Prop.~6.27]{ARSW2}.
We use it in the second statement to replace the subtle question of
evaluating $m(\{\alpha\},\beta)$ with the more straightforward problem
of solving a two-point extremal problem in $H$. Solving that problem
and comparing the result with (\ref{dist}) gives the desired equality.
The third statement is a multiplier condition for showing that three
points are in a complex geodesic; it is \cite[Prop.~17]{R1}. 
\end{proof}

\subsubsection{Geometric formulation}
\label{subsec:Geometric-formulation}

These statements about extremal values for multipliers can be rephrased
in terms of the geometry of $M(H)_{1}$. For $H\in\mathcal{P}$ we
have $M(H)\subset H$ and hence we can use as coordinates, for $m\in M(H)$,
$m\approx\{\langle m,k_{\alpha}\rangle\}$.

To compute $m(W,\alpha)$ we restrict attention to the (multidimensional)
slice $S_{W}$ of the unit ball $M(H)_{1}$, consisting of points
$m$ whose coordinates $\langle m,k_{w}\rangle$ vanish for all $w\in W$.
The value $m(W,\alpha)$ is then $\sup\{\Re(m(\alpha)):m\in S_{W}\}$.

Although this is only a reformulation of the earlier definition of
$m(W,\alpha)$, it does capture a different viewpoint. We will use
boldface, $\mathbf{m}(W,\alpha)$, when we want to emphasize this
geometric viewpoint.

Earlier uses of the geometry of $M(H)_{1}$ to study $H$ are in \cite[Thm.~3.1]{H2}
and \cite[Thm.~4.1]{R1}.

\subsection{Projective space}
\label{subsec:Projective-space}

Our general references for projective space are \cite{ACG,Ha}.

For $V$ a complex vector space, denote the projective space of $V$
by $\mathbb{P}(V)$. It is the space of complex lines of $V$; for
$v\in V\setminus\{0\}$, denote the line $\mathbb{C}v$ in $\mathbb{P}(V)$
by $[v]$. If $V$ has a Hermitian inner product, and that will always
be the case for us, that structure induces a metric on $\mathbb{P}(V)$,
the Fubini--Study metric $d_{FS}$. For reproducing kernels $k_{x},k_{y}$
in the RKHS $H$ we have 
\[
\sin d_{FS}([k_{x}],[k_{y}])=\delta_{H}(k_{x},k_{y}).
\]

If $V\in\mathcal{M}$, then, possibly after rescaling of the basis
elements (which does not change their projective images), $V$ has
a regular conjugation $C$ which is an isometry on $V$. It descends
to a map on $\mathbb{P}(V)$ which we also denote by $C$. This map
is an isometry in the Fubini--Study metric and is an antiholomorphic
involution interchanging, for each $i$, $[k_{i}]$ and $[k^{\#}_{i}]$.

\subsubsection{Rational normal curves}

Rational normal curves are basic algebraic objects in projective geometry.
A map $\Theta(z)=[p_{1}(z):\dots:p_{k}(z)]$ of the complex plane
into $\mathbb{P}^{k-1}$ with the $p_{i}$ linearly independent polynomials
each of degree at most $k-1$ has as its image a rational normal curve.
The standard model for those curves is the Veronese curve $\mathcal{V}_{k}$,
$\mathcal{V}_{k}(z)=[1:z:z^{2}:\dots:z^{k-1}]$, and in fact every
rational normal curve in $\mathbb{P}^{k-1}$ is projectively equivalent
to $\mathcal{V}_{k}$.

\subsubsection{Anticonformal involutions and real structure}
\label{subsec:Anticonformal-involutions-and}

A real anticonformal involution $\tau$ on a complex projective space
$\mathbb{P}(V)$ can be lifted to an antilinear involution $R$ of
$V$ which induces a real structure on $V$. Here we recall the details
of that and establish our notation.

There are two types of anticonformal involutions $\tau$ of $\mathbb{P}(V)$:
real and pseudo-real. Here we are interested in the real anticonformal
involutions and we will often just say involution.

The real involutions are characterized by having a nonempty fixed
point set. In fact, if $V$ is $n$-dimensional, then $\mathbb{P}(V)$
is a $\mathbb{P}^{n-1}$ and the fixed point set of $\tau$ is an
$\mathbb{RP}^{n-1}\subset\mathbb{P}(V)$.

Given an involution $\tau$, by the Fundamental Theorem of Projective
Geometry it has a lift $R$ to an antilinear automorphism of $V$,
and it can be arranged so that $R^{2}=I$. (The pseudo-real involutions
lead to $R^{2}=-I$.) The fixed point set of $R$ is $V_{\mathbb{R}}$,
a real subspace of $V$ of real dimension $n$.

The subspace $V_{\mathbb{R}}$ induces a decomposition $V=V_{\mathbb{R}}\oplus iV_{\mathbb{R}}$
with $R(u+iv)=u-iv$.

Select a real inner product on $V_{\mathbb{R}}$ and let $\langle\cdot,\cdot\rangle$
denote its complexified extension to a Hermitian inner product on
$V$. There it satisfies 
\[
\langle Rf,Rg\rangle=\langle g,f\rangle\quad\text{for all }f,g\in V,
\]
and hence in particular $R$ is an isometry on $V$.

In sum, $R$ is an antilinear isometric involution, a conjugation.
We will use this relationship between involutions and conjugation
in our proofs of Theorems~\ref{thm:a} and \ref{thm:b}.

\section{Results}
\label{sec:Results}

This section has our main results. They could have been presented
as a single theorem with many parts; instead we present several pieces,
each reflecting a different view of the subject, hoping to emphasize
the variety of viewpoints associated with these ideas.

Except where otherwise noted, the spaces in this section are assumed
to be in $\mathcal{P}$.

When considering spaces $DA_{k}(X)$ and interested in results modulo
rescaling of the spaces, there is no canonical choice for $X$ or
$k$. However, Theorem~\ref{conformal equivalence} ensures the stability
under rescaling of statements that all, or certain, points of $X$
are in a complex geodesic.

\subsection{Hilbert space results}
\label{subsec:Hilbert-space-results}

Model spaces are characterized up to rescaling by having a regular
conjugation or, equivalently, an orthogonal Gram matrix.

\begin{thm}
\label{thmhilbert space} The following are equivalent: 
\begin{enumerate}
\item $H$ is a rescaling of a model space. 
\item $H$ is a rescaling of a space $DA_{m}(X)$ for an $X$ which is in
a complex geodesic. 
\item $H$ is a rescaling of a space with a regular conjugation. 
\item $H$ is a rescaling of a space which has an orthogonal Gram matrix. 
\end{enumerate}
\end{thm}

\subsection{Complex ball results}
\label{subsec:Complex-ball-results}

Theorem~\ref{conformal equivalence} says that knowing the rescaling
equivalence class of a space $DA_{n}(X)$ is equivalent to knowing
the conformal equivalence class of $X$. The next theorem gives details
of this relationship for model spaces.

Suppose $H\in\mathcal{P}$; thus $H\sim DA_{m}(X)$ for some $X\subset\mathbb{B}_{m}$.
A triangle in $X$, a three-point subset, is said to be in a complex
geodesic if all three points are in the same complex geodesic.

\begin{thm}
\label{thm:complex ball} The following are equivalent: 
\begin{enumerate}
\item $H$ is a rescaling of a model space. 
\item Every triangle of $X$ lies in a complex geodesic. 
\item Every triangle of $X$ which contains the point $x_{1}$ lies in a
complex geodesic. 
\item $X$ lies in a complex geodesic. 
\end{enumerate}
\end{thm}

It is a result of Brehm and Et-Taoui \cite{BET} that the conformal
equivalence classes of all the triangles in (3) collectively determine
the conformal congruence class of $X$.

\subsection{Multiplier results}
\label{subsec:Multiplier-results}

Working to obtain properties of a Hilbert space from properties of
its multiplier algebra has a rich history, going back at least to
the influential paper \cite{CLW}. A great deal of work has been done
since then, including some that overlaps with results here. That work
uses a variety of languages and viewpoints, some very different from
those here. We will not try to summarize it. Some references are \cite{BB2,BB1,BBF,BBT-1,BET,DH,F,H2}.

Here we show that certain conditions on multipliers suffice to ensure
a space is a model space, and also that we can recast those results
as statements about the geometry of $M(H)_{1}$.

\begin{thm}
\label{thm:3 points in a geodesic}\label{thm:multiplier resuklts}
The following are equivalent: 
\begin{enumerate}
\item $H$ is a rescaling of a model space. 
\item For any three distinct kernel indices $\alpha,\beta,\gamma$, 
\[
m(\{\alpha,\beta\},\gamma)=m(\{\alpha\},\gamma)m(\{\beta\},\gamma).
\]
\item 
\begin{equation}
m(\{2,\dots,n\},1)=\prod^{n}_{j=2}m(\{j\},1)=\prod^{n}_{j=2}\delta(j,1).\label{product of distances}
\end{equation}
\item $H$ has a rescaling which has an orthogonal Gram matrix. 
\end{enumerate}
\end{thm}

\begin{cor}
$H$ is a rescaling of a model space if and only if 
\[
\mathbf{m}(\{2,\dots,n\},1)=\prod^{n}_{j=2}\mathbf{m}(\{j\},1).
\]
\end{cor}

\subsection{Projective space results}
\label{subsec:Projective-space-results}

The fundamental equivalence relation for RKHS is rescaling, an operation
which multiplies each basis element by a nonzero scalar. Passing to
the projectivization trivializes that operation, suggesting that invariant
properties of the space will still be visible in the projective version,
perhaps even more clearly.

Suppose we have the model space $H=DA_{1}(X)$ with $X=\{x_{1},\dots,x_{n}\}\subset\mathbb{B}_{1}$.
Let $B$ be the Blaschke product with zero set $X$. We identify $H$
with $K_{B}$ and regard it as a closed subspace of the Hardy space
$H^{2}$. For $x_{i}\in X$ we have the kernel function $k_{i}(z)=1/(1-\overline{x_{i}}z)$
and the classical conjugation operator $C=C_{B}$ as given by (\ref{conjugation formjla}).
This is a conjugation but not a regular conjugation; rather we have
from (\ref{conjugation formjla}) and (\ref{almost conjugation}),
setting $\theta_{i}=B'(x_{i})^{-1}$, that the dual kernels are given
by
\begin{equation}
k^{\#}_{i}(z)=\theta_{i}Ck_{i}(z)=\theta_{i}\dfrac{B(z)}{z-x_{i}}.\label{correct c}
\end{equation}

Let $P_{H}$ be the orthogonal projection from $H^{2}$ to $K_{B}$.
Define the map $\Lambda$ from $\mathbb{B}_{1}$ into $H$ by $\Lambda(z)=P_{H}(k_{z})$
and use the same notation for the induced map into the projective
space $\mathbb{P}(H)$.

We will see that $\Lambda$ extends to an antiholomorphic map of the
complex plane into projective space and that its image is a rational
normal curve. Such a curve must be projectively equivalent to a Veronese
curve, and we give an explicit form for the equivalence. We also describe
the induced action of the conjugation operator on those curves.

\begin{thm}
\label{main projective} With notation as above: 
\begin{enumerate}
\item We have several formulas for $\Lambda(z)$. The formulas are given
for $z$ in the disk, but they extend by analytic continuation. The
first formula is the explicit formula for the kernel function \emph{in
the space $H$} for evaluating a function at $z$: 
\begin{equation}
\Lambda(z)(w)=P_{H}(k_{z})(w)=\frac{1-\overline{B(z)}B(w)}{1-\overline{z}w},\label{actual kernel}
\end{equation}
\begin{align}
\Lambda(z)=P_{H}(k_{z}) & =\sum^{n}_{i=1}\langle P_{H}(k_{z}),k_{i}\rangle k^{\#}_{i}=\sum^{n}_{i=1}\frac{1}{1-\overline{z}x_{i}}k^{\#}_{i},\label{first projection}\\
\Lambda(z)=P_{H}(k_{z}) & =\sum^{n}_{i=1}\langle P_{H}(k_{z}),k^{\#}_{i}\rangle k_{i}=\sum^{n}_{i=1}\overline{\theta_{i}\left(\frac{B(z)}{z-x_{i}}\right)}k_{i}.\label{new second}
\end{align}
\item $\Lambda$ extends to an antimeromorphic map of $\mathbb{C}$ into
$H$ and to an antiholomorphic map of $\mathbb{C}$ into $\mathbb{P}(H)$.
We will call the projective image $\Gamma$. In particular, for $i=1,\dots,n$,
\[
\Lambda(x_{i})=[k_{i}],\qquad\Lambda(1/\overline{x_{i}})=[k^{\#}_{i}].
\]
\item For $1\leq i\leq n$ set $A_{i}=\frac{1}{1-\overline{z}x_{i}}$. Using
the basis $\{[k^{\#}_{i}]\}$, $[k_{z}]$ has the projective coordinates
\[
[k_{z}]=[A_{1}:\dots:A_{n}].
\]
These coordinates satisfy quadratic equations; for any $i,j$, 
\begin{equation}
(x_{i}-x_{j})A_{i}A_{j}=x_{i}A_{i}-x_{j}A_{j}.\label{quadratic}
\end{equation}
\item $C$ is an anticonformal involution on $\Gamma$; for $z\in\mathbb{C}$,
\[
C\Lambda(z)=\Lambda(1/\overline{z}).
\]
\item The image curve $\Lambda(\mathbb{C})=\Gamma$ is a rational normal
curve. 
\item There is a projective map of $\Gamma$ onto the Veronese curve $\mathcal{V}(z)=[1:z:\dots:z^{n-1}]$.
The map takes $\Lambda(x_{i})=[k_{i}]$ to $\mathcal{V}(x_{i})$ and
$\Lambda(1/\overline{x_{i}})=[k^{\#}_{i}]$ to $\mathcal{V}(1/\overline{x_{i}})$.
The conjugation $C$ induces an anticonformal involution on the curve
$\mathcal{V}$ mapping $\mathcal{V}(z)\mapsto\mathcal{V}(1/\overline{z})$.
It interchanges $[k_{i}]$ and $[k^{\#}_{i}]$.
\end{enumerate}
\end{thm}

We also look at moving information from projective space to Hilbert
space. Let $H$ be a vector space with projectivization $\mathbb{P}(H)$,
and let $\mathcal{V}$ be a standard Veronese curve in $\mathbb{P}(H)$
parameterized by the Riemann sphere, $z\mapsto\mathcal{V}(z)$.

\begin{thm}
\label{thm:222-1} Select a basis $\{L_{i}\}^{n}_{i=1}$ of $H$.
Let $\{\mathcal{V}(\lambda_{i})\}^{n}_{i=1}$ be $n$ distinct points
on $\mathcal{V}$ with each parameter satisfying $|\lambda_{i}|<1$.
Make $H$ a Hilbert space using the Hermitian form $\langle L_{i},L_{j}\rangle=1/(1-\overline{\lambda_{i}}\lambda_{j})$
and thus Gram matrix 
\[
G=\left(\frac{1}{1-\overline{\lambda_{i}}\lambda_{j}}\right)^{n}_{i,j=1}.
\]
With the $\{L_{i}\}$ as reproducing kernels, $H$ is an RKHS. It
is a rescaling of the model space $K_{B}$ where $B$ is the Blaschke
product with zero set $\{\lambda_{i}\}$. The inclusion of $H$ into
$\mathbb{P}(H)$ maps each $L_{i}$ to $[L_{i}]=\mathcal{V}(\lambda_{i})$. 
\end{thm}

\subsubsection{Projective spaces with involutions}

Now a complementary pair of results developing the relation between
the projective geometry of kernel lines and the operator theory of
RKHS. In both we start with a finite dimensional vector space $V$
with projective space $\mathbb{P}(V)$ which has an involution $\tau$.
In Theorem~\ref{thm:a} we establish a purely geometric result that
even if we begin with $V$ which does not have an inner product,
the involution $\tau$ can be used to induce an RKHS structure on
$V$. Under favorable circumstances, the RKHS can be shown to have
an orthogonal Gram matrix and to have its data mapped to a rational
normal curve in $\mathbb{P}(V)$.

In contrast the second result, Theorem~\ref{thm:b}, shows the fundamental
role the operator theoretic Pick property plays, showing that $V$
looks like a space of holomorphic functions on the unit disk. The
theorem has the additional hypothesis that $V\in\mathcal{P}$,
and hence without loss of generality $V$ is a rescaling of some $DA_{k}(X)$.
We again assume the involution $\tau$ interacts in favorable ways
with the data from $V$. We find that the $k$-dimensional structure
of $X$ is an illusion: we can select $k=1$, and $V$ is a model
space, a space of functions on the unit disk. We then also know that
the unit disk maps to a rational normal curve in $\mathbb{P}(V)$
which contains the images of the reproducing kernels and the dual
kernels.

\subsubsection{Theorem~\ref{thm:a}}

We start with $V$ an $n$-dimensional complex vector space ($n\geq3$)
whose projectivization $\mathbb{P}(V)$ has a real antiholomorphic
involution $\tau$. As in Section~\ref{subsec:Anticonformal-involutions-and},
this lifts to an antilinear involution $R$ on $V$, having as fixed
point set the real vector space $V_{\mathbb{R}}$ and inducing the
decomposition $V=V_{\mathbb{R}}\oplus iV_{\mathbb{R}}$ with $R(u+iv)=u-iv$.
We also form a Hermitian inner product with respect to which $R$
is an isometry.

Select $\{k_{i}\}^{n}_{i=1}$, a basis of $V$, with $G$ the associated
Gram matrix. Let $\{k^{\#}_{i}\}^{n}_{i=1}$ be the dual basis, defined
by requiring that for $1\leq i,j\leq n$ we have $\langle k_{i},k^{\#}_{j}\rangle=\delta_{ij}$
or, equivalently, as in (2) of Proposition~\ref{general properties},
as the images of $\{k_{i}\}$ under the linear map with matrix $G^{-1}$.

\begin{thm}
\label{thm:a} If the projective involution $\tau$ maps the projective
image of each kernel function, $[k_{i}]$, to the image of the corresponding
dual vector, $[k^{\#}_{i}]$, i.e., 
\begin{equation}
\tau([k_{i}])=[k^{\#}_{i}]\quad\text{for }i=1,\dots,n,\label{tau2}
\end{equation}
then: 
\begin{enumerate}
\item The Gram matrix $G$ is complex orthogonal: $G^{-1}=\overline{G}$. 
\item Assuming the $2n$ points $\{[k_{1}],\dots,[k_{n}],[k^{\#}_{1}],\dots,[k^{\#}_{n}]\}\subset\mathbb{P}(V)$
are in general position, they lie on a unique real rational normal
curve $\mathcal{V}_{n-1}\subset\mathbb{P}(V)$ invariant under $\tau$. 
\end{enumerate}
\end{thm}

\subsubsection{Theorem~\ref{thm:b}}

We now incorporate the function-theoretic and operator-theoretic structure
of a finite dimensional complete Pick space. Select $H\in\mathcal{P}$
and assume after rescaling that $H=DA_{k}(X)$ for $X=\{x_{1},\dots,x_{n}\}\subset\mathbb{B}_{k}$.
Again we denote the reproducing kernels by $\{k_{i}\}$, their Gram
matrix by $G$, and the dual kernels by $\{k^{\#}_{i}\}$.

\begin{thm}
\label{thm:b} Let $H$ be the RKHS just described. Suppose $\tau:\mathbb{P}(H)\to\mathbb{P}(H)$
is a real antiholomorphic involution lifting to an antilinear isometry
$R:H\to H$ with $R^{2}=I$. Suppose $\tau$ interchanges the projective
images of the reproducing kernels and of the dual kernels in $\mathbb{P}(H)$,
i.e., (\ref{tau2}) holds. Then: 
\begin{enumerate}
\item The Gram matrix is complex orthogonal: $G^{-1}=\overline{G}$. 
\item $H$ is a rescaling of a model space. 
\item The image of the map $\Lambda:\mathbb{D}\to\mathbb{P}(H)$ defined
in Theorem~\ref{main projective} sweeps out a rational normal curve
$\mathcal{V}_{n-1}\subset\mathbb{P}(H)$. 
\end{enumerate}
\end{thm}

\begin{rem}
These ideas apply in related contexts; we discuss two in later sections.
First, for $H=DA_{k}(X)$, even if $k>1$ there are still analogs
of the projection $P_{H}$ and the mapping $\Lambda$. We discuss
that briefly in Section~\ref{subsec:Projectivization-beyond-model-1}.

Second, in the proof of Theorem~\ref{thm:222-1} we show that the
matrix $G$ is positive definite using the information about the size
of the $\lambda_{i}$'s. If those restrictions are relaxed, then $G$
will be the Gram matrix of a reproducing kernel vector space with
an indefinite inner product, a Krein--Pontryagin space. That is discussed
briefly in Section~\ref{subsec:Projectivization-of-Indefinite}. 
\end{rem}

\section{The Proofs}
\label{sec:The-Proofs}

The results in Section~\ref{sec:Results} were presented in a sequence
designed to help tell our story. The proofs in this section are presented
in a sequence designed to help keep the logical structure clear.

\subsection{Proof of complex ball results}
\label{subsec:Proof-of-complex}

We begin with a geometric lemma.

\begin{lem}
\label{lem:three points imply} Suppose $X$ is a set in a complex
ball, $x_{1}\in X$, and every three-point subset of $X$ which contains
$x_{1}$ is in a complex geodesic. Then the entire set $X$ is in
a single complex geodesic. 
\end{lem}

\begin{proof}
This is the analog of the following fact in Euclidean geometry: if
$x_{1}\in X\subset\mathbb{R}^{n}$ and if every three-point subset
of $X$ which includes $x_{1}$ is colinear, then $X$ is a subset
of a line. The proof is the same.
\end{proof}

\begin{proof}[Proof of Theorem~\ref{thm:complex ball}]
Most of the implications for this theorem are automatic. If we show
that condition (3) implies condition (4), we will be done. That implication
is an immediate consequence of Lemma~\ref{lem:three points imply}.
\end{proof}

\subsection{Proof of multiplier result}
\label{subsec:Proof-of-multiplier}

Before proving Theorem~\ref{thm:multiplier resuklts}, we isolate a preliminary
identity for the extremal value $\mu=m(\{2,\dots,n\},1)$ in the case
where $H$ has an orthogonal Gram matrix and $x_{1}=o$.

\begin{lem}
\label{lem:mu_identity}
Under the hypotheses above,
\begin{equation}
\mu=\frac{1}{\|k_{1}\|\|k^{\#}_{1}\|}=\frac{1}{\|k^{\#}_{1}\|^{2}}=\frac{1}{|\lambda_{1}|^{2}}=\frac{\det G}{\det G_{[1]}}.\label{mu}
\end{equation}
\end{lem}

\begin{proof}
From Proposition~\ref{prop:multiplier properties} we know that, writing
$M$ for the multiplier of norm one which attains the value $\mu$
and $F$ for the function in $H$ of norm one which vanishes at $x_{2},\dots,x_{n}$
and maximizes $\Re(F(x_{1}))$, we have from (\ref{mk_eq_f})
\begin{equation}
M\frac{k_{1}}{\|k_{1}\|}=F.\label{starting point-1}
\end{equation}
Evaluating (\ref{starting point-1}) at $x_{1}$ gives $M(x_{1})=\mu$
and $k_{1}(x_{1})=\|k_{1}\|^{2}$. On the right-hand side, $F$ solves
a Hilbert space extremal problem over the one-dimensional space spanned
by $k^{\#}_{1}$, so $F=k^{\#}_{1}/\|k^{\#}_{1}\|$. Evaluating this at
$x_{1}$ gives $1/\|k^{\#}_{1}\|$, and rearranging yields $\mu=(\|k_{1}\|\|k^{\#}_{1}\|)^{-1}$.

Next, since $G$ is orthogonal, $H$ has a regular conjugation and
thus $\|k_{1}\|=\|k^{\#}_{1}\|$. Furthermore, the Gram matrix of $H^{\#}$
is $G^{-1}$, so $\|k^{\#}_{1}\|^{2}$ equals the $(1,1)$ entry of
$G^{-1}=\overline{G}$, which is $\overline{g_{11}}=g_{11}=|\lambda_{1}|^{2}$.
The final equality follows from evaluating the $(1,1)$ entry of $G^{-1}$
by Cramer's rule. 
\end{proof}

We will also use Oppenheim's determinant inequality \cite{Z}.

\begin{lem}[Oppenheim's Determinant Inequality]
\label{lem:oppenheim}
Suppose $A$ and $B$ are positive semidefinite $m\times m$ Hermitian
matrices; then 
\[
\det(A\circ B)\geq\det(A)\prod^{m}_{i=1}b_{ii}.
\]
\end{lem}

\begin{proof}[Proof of Theorem~\ref{thm:multiplier resuklts}]
We may suppose our space $H$ is a $DA_{k}(X)$. From Proposition~\ref{prop:multiplier properties}
we see that the second statement in our theorem is equivalent to knowing
that any three points of $X$ lie in a single geodesic. Hence by Theorem~\ref{thm:complex ball}
the first two statements of our theorem are equivalent.

Now we prove the equivalence of the first and third conditions. If
the first condition holds, then $H$ is a rescaling of a space $K_{B}$
for a Blaschke product $B$ with zero set $X=\{x_{1},\dots,x_{n}\}$.
The multiplier algebra for this space is the classical Hardy space
$H^{\infty}$ \cite{AM}, and hence the multiplier of interest is
the $H^{\infty}$ function $m$ of norm one which vanishes at all
points of $X$ except the first and which maximizes $\Re(m(x_{1}))$.
This is a standard problem in Hardy space theory, and its solution
is the Blaschke product $E$ vanishing on $X\setminus\{x_{1}\}$.
To finish note from equations~(\ref{disk psh}) and (\ref{factor})
that the modulus of the $j$-th Blaschke factor of $E$, $j>1$, is
$\delta(x_{1},x_{j})$. Hence 
\[
m(\{2,\dots,n\},1)=E(x_{1})=\prod^{n}_{j=2}m(\{j\},1)=\prod^{n}_{j=2}\delta(j,1).
\]

We now show that equation~(\ref{product of distances}) implies that
all the $x_{i}$ lie in a single complex geodesic; by Theorem~\ref{thmhilbert space}
that will imply the conclusion we want. We proceed by contradiction:
suppose that after renumbering we have points $\{x_{1},x_{2},x_{3}\}$
which are not in a single geodesic. Hence by the inequality version
of (\ref{3 pt multiplier}) we will have 
\begin{equation}
m(\{2,3\},1)>m(\{2\},1)m(\{3\},1).\label{inequality}
\end{equation}

Let $M(\{2,3\},1)$, $M(\{2\},1)$, and $M(\{3\},1)$ be the multipliers
which produce the extremal values in (\ref{inequality}), and use
similar notation $M(\{j\},1)$ for $j\geq4$. Consider the function
\begin{equation}
A=M(\{2,3\},1)\prod^{n}_{j=4}M(\{j\},1).\label{ggg}
\end{equation}
The function $A$ is a product of multipliers of norm one and hence
is a multiplier of norm at most one. When we evaluate it at $x_{1}$,
the first factor is, by (\ref{inequality}), greater than 
\[
m(\{2\},1)m(\{3\},1)=\delta(2,1)\delta(3,1).
\]
From the second statement in Proposition~\ref{prop:multiplier properties},
the term in the final product of (\ref{ggg}) with index $j$ is $\delta(j,1)$.
Combining these estimates we see that $A(x_{1})>\prod^{n}_{j=2}\delta(j,1)$.
This contradicts equation~(\ref{product of distances}), and that
contradiction completes the proof of the equivalence of the first
and third statements in the theorem.

From Proposition~\ref{general properties} we see that the first
condition of the theorem implies the fourth.

To finish the proof of the theorem we show that the fourth condition
implies the third, which we just saw implies the first. Let $X=\{x_{1},\dots,x_{n}\}\subset\mathbb{B}_{k}$
and let $H$ be the space $DA_{k}(X)$ rescaled with parameters $\lambda_{1},\dots,\lambda_{n}$
chosen so that the Gram matrix $G=(g_{ij})$ of $H$ is orthogonal.

An automorphic change of variables in the ball which moves $x_{1}$
to the origin would produce $J$, a rescaling of $H$. Obtaining the
desired conclusion for $J$ would imply it for $H$. However, for
convenience, and equivalently, we achieve the same effect by continuing
with $H$ and supposing $x_{1}$ is at the origin, $x_{1}=o$.

We have 
\[
g_{ij}=\frac{\lambda_{i}\overline{\lambda_{j}}}{1-\langle x_{i},x_{j}\rangle}.
\]
Let $G_{[1]}$ be the principal submatrix of $G$ obtained by deleting
the first row and column of $G$. We want to show that 
\begin{equation}
m(\{2,\dots,n\},1)=\prod^{n}_{j=2}\delta(j,1).\label{extremal}
\end{equation}
Write $\mu=m(\{2,\dots,n\},1)$. That the right-hand side of (\ref{extremal})
is not larger follows because $H\in\mathcal{P}$. To see that, recall
from (2) of Proposition~\ref{prop:multiplier properties} that for any
$\alpha$, $m(\{\alpha\},1)=\delta(\alpha,1)$. Hence $\prod^{n}_{j=2}M(\{j\},1)$
is a candidate for evaluating the left-hand side of (\ref{extremal}),
and that candidate shows the left-hand side is not smaller than the
right.

For the other inequality, we compute the Schur complement $S=(S_{ij})^{n}_{i,j=2}$
of $g_{11}$ in $G$ \cite{Z}. Since $x_{1}=o$, we have $g_{i1}=\lambda_{i}\overline{\lambda_{1}}$
and $g_{11}=|\lambda_{1}|^{2}$, so the $S_{ij}$ for $2\leq i,j\leq n$
are 
\[
S_{ij}=g_{ij}-\frac{g_{i1}g_{1j}}{g_{11}}=\frac{\lambda_{i}\overline{\lambda_{j}}}{1-\langle x_{i},x_{j}\rangle}-\frac{(\lambda_{i}\overline{\lambda_{1}})(\lambda_{1}\overline{\lambda_{j}})}{|\lambda_{1}|^{2}}.
\]
Algebraic simplification yields 
\begin{equation}
S_{ij}=\frac{\lambda_{i}\overline{\lambda_{j}}}{1-\langle x_{i},x_{j}\rangle}\langle x_{i},x_{j}\rangle.\label{eq:schur_entries}
\end{equation}
Rewrite each $x_{j}$ ($j\geq2$) as its size times a unit vector:
$x_{j}=|x_{j}|\hat{x}_{j}$, and note from (\ref{distance}) that
$|x_{j}|=\delta(o,x_{j})=\delta(x_{1},x_{j})$. Substituting this
back into (\ref{eq:schur_entries}) gives 
\[
S_{ij}=\delta(x_{i},x_{1})\bigl((G_{[1]})_{ij}\cdot\langle\hat{x}_{i},\hat{x}_{j}\rangle\bigr)\delta(x_{j},x_{1}).
\]
Thus, defining the $(n-1)\times(n-1)$ matrices $B=(B_{ij})^{n}_{i,j=2}=(\langle\hat{x}_{i},\hat{x}_{j}\rangle)^{n}_{i,j=2}$
and $D=\operatorname{diag}(\delta(x_{1},x_{2}),\dots,\delta(x_{1},x_{n}))$,
we have 
\begin{equation}
S=D(G_{[1]}\circ B)D,\label{111}
\end{equation}
where $\circ$ denotes the entrywise (Hadamard) product.

By the properties of the Schur complement, 
\begin{align}
\det G & =g_{11}\det(S)=|\lambda_{1}|^{2}\det(S)\label{222}\\
 & =|\lambda_{1}|^{2}\left(\prod^{n}_{i=2}\delta(x_{i},x_{1})^{2}\right)\det(G_{[1]}\circ B),\nonumber 
\end{align}
and hence 
\[
\frac{\det G}{\det G_{[1]}}=|\lambda_{1}|^{2}\left(\prod^{n}_{i=2}\delta(x_{i},x_{1})^{2}\right)\frac{\det(G_{[1]}\circ B)}{\det G_{[1]}}.
\]
Using Lemma~\ref{lem:mu_identity}, this becomes 
\begin{equation}
\mu=\frac{1}{\mu}\left(\prod^{n}_{i=2}\delta(x_{i},x_{1})^{2}\right)\frac{\det(G_{[1]}\circ B)}{\det G_{[1]}}.\label{444}
\end{equation}
Applying Lemma~\ref{lem:oppenheim} to (\ref{444}) and recalling that
each diagonal entry of $B$ is $B_{ii}=\langle\hat{x}_{i},\hat{x}_{i}\rangle=1$
gives 
\[
\mu^{2}\leq\prod^{n}_{i=2}\delta(x_{i},x_{1})^{2},
\]
which is a rewriting of the desired (\ref{extremal}). That completes
the proof of (\ref{extremal}) and hence of the theorem. 

The corollary to the theorem follows from item (3) of the theorem
together with the discussion of the relation between extremal multiplier
values and the geometry of $M(H)_{1}$.
\end{proof}

\begin{rem}
There is an alternative path to finish the proof of Theorem~\ref{thm:multiplier resuklts}
without going through the third condition of the theorem. If we then
use all of (\ref{extremal}) (we only used the fact that the left-hand
side was no larger), it is possible to show that equality holds in
our use of Oppenheim's lemma. That is enough to conclude that $B$
is a rank-one matrix, and that implies that $X$, which contains the
origin, is in a complex slice through the origin. 
\end{rem}

\begin{rem}
The quantities we used are geometric data describing the $n$-point
set $X$. The matrix $D$ records lengths. The entries of $B$ encode
angles: $\langle\hat{x}_{i},\hat{x}_{j}\rangle$ is the (complex)
cosine of the angle of intersection at $x_{1}$ of the real Bergman
geodesics $x_{1}x_{i}$ and $x_{1}x_{j}$. (With $x_{1}$ at the origin
that is the angle at the origin between the Euclidean rays $ox_{i}$
and $ox_{j}$.) In the case considered in the theorem it turned out
that $B$ had rank one. If we start with a more general $H=DA_{k}(X)$
and follow the same analytical path, we will obtain a matrix $B$
whose rank is the minimal dimension of a totally geodesic complex
submanifold containing $X$. If a point of $X$ is at the origin,
then that number is the dimension of the span of $X$. In either case
the matrices $B$ and $D$ together depend on $(n-1)^{2}$ real parameters
and are a set of moduli for the conformal equivalence classes of $n$-point
sets in the complex ball. These and related geometric ideas are developed
in \cite[Sec.~6]{R2}.
\end{rem}

\subsection{Proof of Hilbert space results}
\label{subsec:Proof-of-Hilbert-1}

\begin{proof}[Proof of Theorem~\ref{thmhilbert space}]
The equivalence of the first two statements follows from the definitions.
From Proposition~\ref{general properties} we see that the first
condition implies both the third and the fourth, and those two are
equivalent to each other. Hence to finish it suffices to show condition
(4), that a rescaling of the space has an orthogonal Gram matrix,
implies condition (1), that the space is a rescaling of a model space.
That implication is contained in Theorem~\ref{thm:multiplier resuklts}. 
\end{proof}

\subsection{Proof of projective space results}
\label{subsec:Proof-of-projective}

\begin{proof}[Proof of Theorem~\ref{main projective}]
For the first formula for $P_{H}(k_{z})$, recall that $H$ is the
orthogonal complement of $BH^{2}$; hence the projection $P_{H}$
equals the identity minus the orthogonal projection onto $BH^{2}$.
Formula~(\ref{actual kernel}) follows from this \cite{GR}. The
formulas for the projection $P_{H}$ in (\ref{first projection})
and (\ref{new second}) both hold because they are expansions with
respect to a dual pair of basis vectors. In both cases the projection
operator can be removed inside the inner products because the basis
vectors are in $H$. We then use the reproducing property of kernel
functions to evaluate the inner products and insert the specific formulas
for the kernels and conjugate kernels from (\ref{almost conjugation}).

From (\ref{first projection}) we see that $\Lambda$ has an antimeromorphic
extension to all of $\mathbb{C}$. To see that the map extends by
continuity to an antiholomorphic map into projective space, we need
to analyze what happens near the potential singularities at points
$z=1/\overline{x}_{i}$. We look at $[(1-\overline{z}x_{i})\Lambda(z)]$
which, except at the problem point, is an alternative projective coordinate
description of $[\Lambda(z)]$. In this new coordinate description
it is clear that $\Lambda$ extends by continuity to $z=1/\overline{x_{i}}$
where it is a locally antiholomorphic map into projective space and
takes the value $[k^{\#}_{i}]$.

Formula~(\ref{quadratic}) in (3) is obtained by straightforward
computation: 
\[
(x_{i}-x_{j})A_{i}A_{j}=\frac{x_{i}-x_{j}}{(1-\overline{z}x_{i})(1-\overline{z}x_{j})}=\frac{x_{i}}{1-\overline{z}x_{i}}-\frac{x_{j}}{1-\overline{z}x_{j}}=x_{i}A_{i}-x_{j}A_{j}.
\]

For item (4) we establish the formula 
\begin{equation}
C\Lambda(z)=\Lambda(1/\overline{z}).\label{lamda}
\end{equation}
Using formula~(\ref{first projection}) we obtain a representation
of $\Lambda(z)$ in the basis $\{k^{\#}_{i}\}$. We apply the antilinear
conjugation $C$ and take note of (\ref{correct c}). That gives a
representation of the left-hand side of (\ref{lamda}) in the reproducing
kernel basis $\{k_{i}\}$ with coefficients 
\[
\overline{\theta_{i}}\frac{1}{1-z\overline{x}_{i}}.
\]
To evaluate the right-hand side of (\ref{lamda}) we evaluate (\ref{new second})
at the argument $1/\overline{z}$, which produces an expansion with
respect to the same basis $\{k_{i}\}$ with coefficients 
\[
\overline{\theta_{i}}\overline{\left(\frac{B(1/\overline{z})}{1/\overline{z}-x_{i}}\right)}=z\,\overline{B(1/\overline{z})}\overline{\theta_{i}}\frac{1}{1-z\overline{x}_{i}}.
\]
Since the scalar factor $z\,\overline{B(1/\overline{z})}$ is independent
of $i$ the two sets of coordinates represent the same point in projective
space, proving (\ref{lamda}).

The value $\Lambda(x_{i})=[k_{i}]$ is a consequence of setting $z=x_{i}$
in (\ref{first projection}). Applying $C$ to this result and noting
(\ref{lamda}) shows that $\Lambda(1/\overline{x_{i}})=[Ck_{i}].$
Recalling that $Ck_{i}$ is a scalar multiple of $k^{\#}_{i}$ and
that we are looking at the projective points shows $\Lambda(1/\overline{x_{i}})=[k^{\#}_{i}].$ 

We now want to see that $\Gamma=\Lambda(\mathbb{C})$ is a rational
normal curve. Using (\ref{first projection}) we find the coordinate
representation 
\[
\Lambda(z)=\left[\frac{1}{1-x_{1}\overline{z}}:\dots:\frac{1}{1-x_{n}\overline{z}}\right].
\]
(We are interested in the projective equivalence class of the curve;
hence knowing in what basis these are coordinates is not important,
as projective equivalence washes out any change of basis.)

We are dealing with projective coordinates; hence we can multiply
through by the product of the denominators and obtain a new representation:
\begin{equation}
\Lambda(z)=\left[\prod_{j\neq1}(1-x_{j}\overline{z}):\dots:\prod_{j\neq n}(1-x_{j}\overline{z})\right].\label{polynomial}
\end{equation}
In particular, if we evaluate at $z=1/\overline{x_{i}}$, then every
coordinate except the $i$-th has a factor of zero, and because we
are in projective space we can normalize the remaining $i$-th coordinate
to one.

Let $\mathrm{P}_{n-1}$ be the space of polynomials of degree at most
$n-1$. The form of the coordinates in (\ref{polynomial}) together
with their values at the points $\{1/\overline{x_{i}}\}$ show that
$\Lambda$ is a polynomial curve in $\overline{z}$ whose coordinates
form a basis of $\mathrm{P}_{n-1}$. Thus $\Gamma=\Lambda(\mathbb{C})$
is a rational normal curve, which by classical results from algebraic
geometry \cite{Ha} must be projectively equivalent to the Veronese
curve $\mathcal{V}(z)=[1:z:\dots:z^{n-1}]$. That is, there must be
an invertible linear map $A$ which for all $z$ takes the coordinate
vector of $\Lambda(z)$ to the coordinate vector of $\mathcal{V}(\overline{z})$
(or, after conjugating coordinates, $\mathcal{V}(z)$): 
\begin{equation}
A(\Lambda(z))^{t}=(\mathcal{V}(z))^{t}.\label{matrix}
\end{equation}
In particular, noting that the same parameter values show up on both
sides, we see 
\begin{align*}
A[k^{\#}_{i}] & =A\Lambda(1/\overline{x_{i}})=Ae_{i}=A[0:\dots:0:1:0:\dots:0]\\
 & =\mathcal{V}(1/\overline{x_{i}})=[1:1/\overline{x_{i}}:\dots:1/\overline{x_{i}}^{n-1}]
\end{align*}
and 
\[
A[k_{i}]=A\Lambda(x_{i})=\mathcal{V}(x_{i})=[1:x_{i}:\dots:x^{n-1}_{i}].
\]
In particular, $A^{t}$ is a Vandermonde matrix with $(i,j)$ entry
$(\overline{x_{i}})^{-j+1}$. 
\end{proof}

Before proving Theorem~\ref{thm:222-1} via direct inner product construction,
we recall the Cauchy determinant formula and Sylvester's positivity criterion.

\begin{prop}[Cauchy Determinant Formula]
\label{prop:(Cauchy-Determinant-Formula)} The determinant of the
matrix 
\begin{equation}
G=\left(\frac{1}{1-\overline{\lambda}_{i}\lambda_{j}}\right)^{n}_{i,j=1}\label{gmm}
\end{equation}
is given by 
\begin{equation}
\det G=\frac{\prod_{1\leq i<j\leq n}|\lambda_{i}-\lambda_{j}|^{2}}{\prod_{1\leq i,j\leq n}(1-\overline{\lambda}_{i}\lambda_{j})}.\label{det}
\end{equation}
\end{prop}

Given a matrix $J$, for $k=0,1,\dots,n$ let $J_{k}$ be the submatrix
of $J$ obtained by removing the top $k$ rows and the leftmost $k$
columns. Set $D_{k}=\det J_{k}$ with the convention that $D_{0}=1$.

\begin{prop}[Sylvester's Positivity Criterion]
\label{prop:(Sylvester's-positivity-criterio} If $D_{k}>0$ for
$k=0,1,\dots,n-1$, then $J$ is positive definite. 
\end{prop}

\begin{cor}
\label{cor:G_pos_def}
If $|\lambda_{i}|<1$ for $i=1,\dots,n$ and the $\lambda_{i}$ are distinct,
then the Gram matrix $G$ of (\ref{gmm}) is positive definite. Hence the
space $J$ with formal basis vectors 
\begin{equation}
\left\{ r_{i}(t)=\frac{1}{1-\overline{\lambda_{i}}t}\right\} ^{n}_{i=1}\label{basis}
\end{equation}
and with the Hermitian product $\langle r_{i},r_{j}\rangle=r_{i}(\lambda_{j})$
generated by $G$ is a Hilbert space. 
\end{cor}

\begin{proof}[Proof of Corollary~\ref{cor:G_pos_def} and Theorem~\ref{thm:222-1}]
A simple approach to Theorem~\ref{thm:222-1} is to accept what we
know about model spaces. If we form the Blaschke product $B$ with
the $\{\lambda_{i}\}$ as its zeros, then the analysis in the proof
of the sixth statement of Theorem~\ref{main projective} shows that
the model space $K_{B}$ will lead to the desired set on the Veronese
curve.

An alternative approach avoiding function theory (Blaschke products,
etc.) is to construct a space directly from the given inner product
data. Let $J$ be the vector space with formal basis elements (\ref{basis})
given as functions of an abstract parameter $t$, and with the Hermitian
product $\langle r_{i},r_{j}\rangle=r_{i}(\lambda_{j})$. Note that these
$\{r_{i}\}$ are reproducing kernels in the sense that if $f(t)=\sum^{n}_{i=1}a_{i}r_{i}(t)$,
then $\langle f,r_{j}\rangle=f(\lambda_{j})$.

To show this construction gives a Hilbert space we need to know that
this inner product is positive definite, or equivalently that the
associated Gram matrix $G$ in (\ref{gmm}) is positive definite. We
use Proposition~\ref{prop:(Sylvester's-positivity-criterio}. To show
the necessary positivity conditions on determinants we use formula~(\ref{det})
and note that that formula applies equally to $G$ and all of the
principal submatrices $G_{k}$ we must consider. Since the $\lambda_{i}$
are distinct, all factors in the numerator of (\ref{det}) are strictly
positive. The factors in the denominator are of two types: those with
$i\neq j$, which occur in complex conjugate pairs $(1-\overline{\lambda}_{i}\lambda_{j})(1-\overline{\lambda}_{j}\lambda_{i})=|1-\overline{\lambda}_{i}\lambda_{j}|^{2}>0$
and hence have a positive product, and those with $i=j$, which are
$1-|\lambda_{i}|^{2}>0$ because $|\lambda_{i}|<1$. Thus $D_{k}>0$
for all $k$, and $G$ is positive definite, proving Corollary~\ref{cor:G_pos_def}.

Consequently, equipping $H$ with the inner product $\langle L_{i},L_{j}\rangle=(1-\overline{\lambda_{i}}\lambda_{j})^{-1}$
makes $H$ an $n$-dimensional RKHS whose Gram matrix coincides with
that of $K_{B}$, where $B$ is the Blaschke product with zeros $\{\lambda_{i}\}^{n}_{i=1}$.
In particular, $H$ is a rescaling of $K_{B}$, and by Theorem~\ref{main projective}(6)
there is a projective equivalence identifying $\mathbb{P}(H)$ with
$\mathbb{P}(K_{B})$ and mapping each $[L_{i}]$ to $\mathcal{V}(\lambda_{i})$. 
\end{proof}

\subsubsection{Proof of Theorem~\ref{thm:a}}

\begin{proof}[Proof of Theorem~\ref{thm:a}]
From (\ref{tau2}) we know that $R$, the antilinear isometric lift
of $\tau$, obeys 
\begin{equation}
R(k_{i})=c_{i}k^{\#}_{i}\quad(i=1,\dots,n)\label{eq:line-incidence-scalar-1}
\end{equation}
for nonzero scalars $c_{i}$. Rescaling the basis elements to $\tilde{k}_{i}=d_{i}k_{i}$
transforms the dual basis to $\tilde{k}^{\#}_{i}=\overline{d}^{-1}_{i}k^{\#}_{i}$
and gives $R(\tilde{k}_{i})=(\overline{d}^{2}_{i}c_{i})\tilde{k}^{\#}_{i}$.
Choosing $d_{i}=\overline{c}^{-1/2}_{i}$ (and relabeling $\tilde{k}_{i}$
as $k_{i}$) reduces (\ref{eq:line-incidence-scalar-1}) to $R(k_{i})=k^{\#}_{i}$
for all $i=1,\dots,n$. By item (5) of Proposition~\ref{general properties},
the Gram matrix $G=(g_{ij})$ is therefore complex orthogonal: $G^{-1}=\overline{G}$,
establishing (1).

To prove (2), work in the homogeneous coordinate system on $\mathbb{P}(V)\cong\mathbb{CP}^{n-1}$
associated with the basis $\{k_{1},\dots,k_{n}\}$, so that $[k_{1}],\dots,[k_{n}]$
are the standard coordinate points $[e_{1}],\dots,[e_{n}]$. By item
(2) of Proposition~\ref{general properties} and part (1) above,
$\Gamma=G^{-1}=\overline{G}$; since $G$ is Hermitian ($\overline{g_{mj}}=g_{jm}$),
we have 
\[
k^{\#}_{m}=\sum^{n}_{j=1}\gamma_{mj}k_{j}=\sum^{n}_{j=1}g_{jm}k_{j}\quad(m=1,\dots,n).
\]
Hence the dual points $[k^{\#}_{1}],\dots,[k^{\#}_{n}]$ are represented
in these coordinates by the columns of $G$. Moreover, $GG^{t}=G\overline{G}=I_{n}$.

The space of homogeneous quadrics on $\mathbb{CP}^{n-1}$, functions
$Q(Z)=\sum_{1\le i\leq j\le n}q_{ij}Z_{i}Z_{j}$, has dimension $\binom{n+1}{2}$.
The requirement that its zero set contains the $n$ coordinate points
$[e_{1}],\dots,[e_{n}]$ eliminates the $n$ diagonal terms $Z^{2}_{i}$,
leaving an $\binom{n}{2}$-dimensional space of quadrics $Q(Z)=\sum_{1\leq i<j\leq n}q_{ij}Z_{i}Z_{j}$.
Requiring $Q$ to vanish at the $n$ dual points imposes the $n$
linear conditions 
\[
\sum_{1\le i<j\le n}q_{ij}g_{im}g_{jm}=0\quad(m=1,\dots,n).
\]
However, these conditions are not independent. Summing them over $m=1,\dots,n$
yields 
\[
\sum_{1\le i<j\le n}q_{ij}(GG^{t})_{ij}=\sum_{1\le i<j\le n}q_{ij}\delta_{ij}=0.
\]
Hence those $n$ linear constraints impose at most $n-1$ independent
conditions on $Q$. Thus the space of quadrics $Q$ which vanish simultaneously
on the $2n$-point set $S=\{[k_{1}],\dots,[k_{n}],[k^{\#}_{1}],\dots,[k^{\#}_{n}]\}$
has dimension at least $\binom{n}{2}-(n-1)=\binom{n-1}{2}$, which
is positive with our assumption that $n\geq3$. For $2n$ points in
general position in $\mathbb{CP}^{n-1}$, the common zero locus of
$\binom{n-1}{2}$ independent quadrics is a unique complex rational
normal curve $\mathcal{V}_{n-1}\subset\mathbb{P}(V)$ \cite[Lecture~1]{Ha}.

Finally, because $\tau$ is an antiholomorphic projective automorphism
of $\mathbb{P}(V)$, the image $\tau(\mathcal{V}_{n-1})$ is also
a rational normal curve. By (\ref{tau2}) and $\tau^{2}=\mathrm{id}$,
$\tau$ permutes $S$ ($\tau(S)=S$), so $\tau(\mathcal{V}_{n-1})$
passes through the same $2n$ points $S$. By the uniqueness of the
rational normal curve containing $S$, we must have $\tau(\mathcal{V}_{n-1})=\mathcal{V}_{n-1}$;
thus $\mathcal{V}_{n-1}$ is invariant under the real structure $\tau$,
i.e., it is a real rational normal curve. 
\end{proof}

\subsubsection{Proof of Theorem~\ref{thm:b}}
\label{subsec:Proof-of-thm-b}

\begin{proof}[Proof of Theorem~\ref{thm:b}]
Applying Theorem~\ref{thm:a}(1) directly to $V=H$ shows that after
rescaling the kernels $k_{i}$ (which leaves their projective images
$[k_{i}]$ unchanged), $R$ is a regular conjugation and the Gram
matrix satisfies $G^{-1}=\overline{G}$, proving (1).

Since $H\in\mathcal{P}$ has a rescaling with an orthogonal Gram matrix,
Theorem~\ref{thmhilbert space} implies that $H$ is a rescaling
of a model space $K_{B}$ for a Blaschke product $B$ of degree $n$,
establishing (2). Finally, applying Theorem~\ref{main projective}(5)
to this model space shows that the projective evaluation curve $\Lambda(z)=[k_{z}]$
defined in Theorem~\ref{main projective} sweeps out a rational
normal curve $\mathcal{V}_{n-1}\subset\mathbb{P}(H)$, proving (3). 
\end{proof}

\section{Extensions}
\label{sec:Extensions}

\subsection{On the various hypotheses}

\subsubsection{The use of the Pick property}
\label{subsec:The-use-of oick}

The assumption $H\in\mathcal{P}$ ensured that $H$ was a rescaling
of some $DA_{k}(X)$, and many of our results were explicitly for
spaces of that form. On the other hand, some results, for instance
relating regular conjugations and orthogonal Gram matrices, are freestanding;
for instance, Theorem~\ref{thm:222-1} did not have the assumption
that $H\in\mathcal{P}$.

Lemma~\ref{lem:three points imply} says that if every three-point
subset of a set is in a geodesic, then the entire set is in a geodesic.
That proof uses the fact that there is some, possibly high dimensional,
ball which contains all the points being considered, a consequence
of the assumption $H\in\mathcal{P}$. Without such an umbrella it
may not be possible to pass results from regular subspaces to a containing
space; that happens, for instance, in the work of Quiggin discussed
in Section~7 of \cite{R2}.

It is an interesting open question if there is a finite dimensional
RKHS which has a regular conjugation operator and which is not a model
space. From \cite[Thm.~28]{R1} we know that cannot happen in a three
dimensional space.

\subsubsection{Finite dimensionality}
\label{subsec:Finite-Dimensionality}

If $B$ is an infinite Blaschke product, then $K_{B}$ still has a
conjugation operator, and many of the questions we consider here have
analogs in that context. If $B$ is an interpolating Blaschke product,
there is an interesting substitute for a regular conjugation operator.
That result, which played a role in the early history of the study
of interpolating sequences for the Hardy space, is discussed in \cite[Exercise~9.54]{AM}
and \cite[Sec.~7.3.1]{ARSW2}.

\subsubsection{Projectivization beyond model spaces}
\label{subsec:Projectivization-beyond-model-1}

In Section~\ref{subsec:Projective-space-results} we started with
a model space $H$, introduced the orthogonal projection $P$ of the
Hardy space onto $H$, and used $P$ to define a map $\Lambda$ of
the disk into $H$ and $\mathbb{P}(H)$. We then used the reproducing
kernel basis and its dual basis to represent and study $\Lambda$.

An analogous construction can be made for any $DA_{k}(X)$, $k\geq1$.
For convenience here we set $k=2$. Start with $H=DA_{2}(X)$ with
kernel functions $\{k_{i}\}$ and dual basis $\{k^{\#}_{i}\}$. The
space $H$ sits inside $DA_{2}$; let $P_{H}$ be the orthogonal projection
from $DA_{2}$ to $H$. Define $\Lambda$ mapping $\mathbb{B}_{2}$
into $H$ and from there into $\mathbb{P}(H)$ by $\Lambda(z)=P_{H}(k_{z})$.
As before, $P_{H}(k_{z})$ is the reproducing kernel in the space
$H$ for the point $z$, and we can use $\{k_{i}\}$ and $\{k^{\#}_{i}\}$
to give representations of $P_{H}$ and hence formulas for $\Lambda$:
\begin{align}
\Lambda(z) & =\sum^{n}_{i=1}k_{z}(x_{i})k^{\#}_{i}=\sum^{n}_{i=1}\frac{1}{1-\langle x_{i},z\rangle}k^{\#}_{i},\label{name}\\
\Lambda(z) & =\sum^{n}_{i=1}\langle k_{z},k^{\#}_{i}\rangle k_{i}.\nonumber 
\end{align}

The first formula shows that $\Lambda$ extends by continuity to an
antiholomorphic map defined on $\mathbb{C}^{2}$ minus the union of
the finite set of hyperplanes on which a reproducing kernel becomes
singular, namely $z^{*}$ with some $\langle z^{*},x_{i}\rangle=1$.
To study the behavior of $\Lambda$ near the simple points $z^{*}$
of this singular set, those for which $\langle z^{*},x_{i}\rangle=1$
for exactly one index $i$, we proceed as in the one-variable case,
multiplying the coordinate vector for $\Lambda$ by a scalar function
which cancels the singularity near $z^{*}$. This allows $\Lambda$
to be extended by continuity to an antiholomorphic function at $z^{*}$
taking the value $\Lambda(z^{*})=[k^{\#}_{i}]$. This analysis fails
at points where those singular hyperplanes intersect, and we make
no further analysis of that case.

For model spaces we found a second-degree equation (\ref{quadratic})
relating pairs of projective coordinates; here we have a third-degree
equation for triples of points. For $x_{i}\in X$, set $A_{i}(z)=\overline{k_{x_{i}}(z)}$,
so $[A_{1}:\dots:A_{n}]$ are projective coordinates of $\Lambda(z)$.
Consider three indices, for instance $i=1,2,3$. The corresponding
$\{x_{i}\}$ are three points in a two-dimensional space; hence for
some scalars $\{a_{i}\}$, not all zero, we have $\sum^{3}_{i=1}a_{i}x_{i}=0$.
By direct computation, 
\[
\sum^{3}_{i=1}\frac{a_{i}}{A_{i}}=\sum^{3}_{i=1}a_{i}.
\]
Clearing the fractions produces a cubic equation in the $A_{i}$'s.
An analogous result holds for point sets in higher dimensions.

\subsubsection{Projectivization of indefinite model spaces}
\label{subsec:Projectivization-of-Indefinite}

In Section~\ref{subsec:Proof-of-projective}, when proving Theorem~\ref{thm:222-1},
we used points $\{\mathcal{V}(\lambda_{i})\}^{n}_{i=1}$ with $|\lambda_{i}|<1$
and let $V$ be the complex vector space with the corresponding basis
vectors. We placed a Hermitian form on the space, and using the size
of the $\lambda_{i}$'s we were able to show that the form was positive
definite and hence that $V$ was a Hilbert space. We now look briefly
at what happens when we make a similar construction but drop the requirement
that the $\lambda_{i}$'s are in the unit disk (while still requiring
that none lie on the unit circle, as our construction collapses in
that case).

If the Gram matrix (\ref{gmm}) is indefinite, then $V$ together
with the Hermitian form generated by $G$ is an indefinite inner product
space, a Pontryagin space, also called an indefinite model space because
of the form of the kernel basis. These spaces form a rich and richly
studied topic with many similarities to the theory of model spaces;
references include \cite{ADR,AK-1,DR,Ro}. Here we indicate briefly
how they fit with our earlier discussion.

If a finite dimensional space $H$ has an indefinite Hermitian form
$\langle\cdot,\cdot\rangle$, then there is an orthogonal direct sum
decomposition $H=J\oplus K$ with $J$ a Hilbert space and $K$ the
anti-space of a Hilbert space; that is, the space $K$ with the form
$-\langle\cdot,\cdot\rangle$ is a Hilbert space. The dimension of
$K$, often denoted by $\kappa$, is called the (negative) index of
$H$. A basis of such a space can be designated as reproducing kernels
forming an indefinite reproducing kernel space, and, as with the definite
case, the Gram matrix---the matrix of inner products of the reproducing
kernels---encodes the structure. We look at the case where the Gram
matrix $G=(g_{ij})$ takes the familiar form 
\begin{equation}
g_{ij}=\frac{1}{1-\overline{\lambda}_{i}\lambda_{j}}.\label{ramagain}
\end{equation}

This is the same as the matrix (\ref{gmm}), but now we no longer
suppose that the $\lambda_{i}$ satisfy $|\lambda_{i}|<1$. We saw
that the Gram matrix was positive definite when that held and hence
the associated Hermitian form was a Hilbert space inner product. Here
we will consider the general case.

Suppose $J$ and $D_{0},\dots,D_{n}$ are as described before Proposition~\ref{prop:(Sylvester's-positivity-criterio}.
Here is the criterion we will use:

\begin{prop}[Jacobi's Theorem]
\label{prop:(Jacobi's-Theorem)-Suppose} The dimension of the
maximal subspace on which $J$ is negative definite is equal to the
number of changes of sign in the sequence $D_{0},D_{1},\dots,D_{n}$. 
\end{prop}

\begin{cor}
If the matrix $G$ is given by (\ref{gmm}), then $\kappa$, the negative
index of $V$ (the dimension of a maximal subspace of $V$ on which
$G$ is negative definite), is the number of indices $i$ for which
$|\lambda_{i}|>1$. 
\end{cor}

\begin{proof}
To use the proposition we need to compute the number of sign changes
in the sequence $\{D_{k}\}$. For each submatrix $G_{k}$ we compute
the determinant using Proposition~\ref{prop:(Cauchy-Determinant-Formula)}.
When we use formula~(\ref{det}), we see that as before all the factors
in the numerator are positive, and the factors in the denominator
with $i\neq j$ occur in complex conjugate pairs and so give a positive
product. The remaining factors in the denominator, the cases $i=j$,
are positive if $|\lambda_{i}|<1$ and are negative if $|\lambda_{i}|>1$.
Each time the passage from computing $D_{k}$ to $D_{k+1}$ involves
losing an index $i$ for which $|\lambda_{i}|>1$, there will be a
sign change in the sequence of $D_{k}$. With these observations the
corollary follows from the proposition. 
\end{proof}

\subsection{The mapping $H\longrightarrow H^{\#}$}

It is straightforward that $(H^{\#})^{\#}=H$ and also that the Gram
matrices of $H$ and $H^{\#}$ are inverse to each other. However,
little seems known about passing facts between the two spaces. Here
are some things we know.

\begin{thm}
\label{H sharp} Let $H$ be a finite dimensional RKHS. 
\begin{enumerate}
\item $H\in\mathcal{M}$ if and only if $H^{\#}\in\mathcal{M}$. 
\item $H\in\mathcal{M}$ is not necessary for $H^{\#}\in\mathcal{P}$. 
\item $H\in\mathcal{P}$ is not sufficient for $H^{\#}\in\mathcal{P}$. 
\end{enumerate}
\end{thm}

\begin{proof}
We saw in item (9) of Proposition~\ref{general properties} that
if $H$ is a model space associated to the Blaschke product $B$ with
zero set $X$, then $H^{\#}$ is a rescaling of the model space associated
with $\overline{B}$ (with zero set $\overline{X}$). This gives one
implication in the first statement, and by symmetry also gives the
converse.

For the second statement, suppose we have $Y\subset\mathbb{B}_{1}\subset\mathbb{B}_{2}$
and $J=DA_{2}(Y)$. Let $X$ be a very small modification of $Y$,
still in $\mathbb{B}_{2}$ but not in any complex geodesic, and set
$H=DA_{2}(X)$. By construction $H\notin\mathcal{M}$. However, $J^{\#}\in\mathcal{M}\subset\mathcal{P}$,
and being in $\mathcal{P}$ is an open condition on positive definite
Gram matrices. Hence $H^{\#}$, whose Gram matrix is arbitrarily close
to that of $J^{\#}$ for sufficiently small perturbations, is also
in $\mathcal{P}$.

For the third statement, select $0<a,b<1$ and $X=\{(0,0),(a,0),(0,b)\}\subset\mathbb{B}_{2}$,
in some sense the extreme opposite of $X$ being in a single geodesic.
The Gram matrix of $H=DA_{2}(X)$ has the form 
\[
G=\begin{pmatrix}1 & 1 & 1\\
1 & * & 1\\
1 & 1 & *
\end{pmatrix}.
\]
Here $H\in\mathcal{P}$ and the Gram matrix of $H^{\#}$ is $G^{-1}$.
By explicit computation, the $(2,3)$ entry of $G^{-1}$ is zero,
which we noted in Section~\ref{subsec:DA-spaces} is impossible for
a space in $\mathcal{P}$. 
\end{proof}

\end{document}